\documentclass[reqno,12pt,a4paper]{amsart}
\usepackage{amscd,amsfonts,amssymb,amsthm,latexsym}
\usepackage{mathtools}
\usepackage{bm}
\usepackage{srcltx}
\usepackage{url}
\theoremstyle{plain}
\newtheorem{theorem}{Theorem}[section]
\newtheorem*{theorem*}{Theorem}
\newtheorem{corollary}{Corollary}[section]
\newtheorem{lemma}{Lemma}[section]
\newtheorem{proposition}{Proposition}[section]

\theoremstyle{definition}

\newtheorem*{definition*}{Definition}

\theoremstyle{remark}

\newtheorem*{remark*}{Remark}

\numberwithin{equation}{section}

\begin{document}
\raggedbottom

\title[Lattice points on short arcs and divisors in short intervals]{Lattice points on short arcs and divisors in short intervals}

\author{Artyom Radomskii}

\begin{abstract}
Using a joint radical inequality, we show that for any $\varepsilon>0$ the number of lattice points on an arc of length $R^{1-\varepsilon}$ of the circle \mbox{$u^2+v^2=R^2$} is bounded by a constant depending only on $\varepsilon$. This proves a conjecture of Cilleruelo and Granville. We obtain a more general result for positive definite integral binary quadratic forms. We also show that for any $\varepsilon>0$ the number of divisors of a positive integer $m$ lying in the interval $[x,x+xm^{-\varepsilon}]$ is bounded by a constant depending only on $\varepsilon$. The latter result implies a conjecture of Ruzsa. As an application, we obtain an estimate for the $L^4$-norm
of trigonometric polynomials with frequencies in the set
$\{F(n):n\in\mathbb{N},\ N\le n\le N+N^\gamma\}$,
where $F$ is an integer-valued polynomial of degree at least
two and $\gamma\in(0,1)$.
\end{abstract}

\address{HSE University, Moscow, Russian Federation}
\email{artyom.radomskii@mail.ru}

\maketitle

\section{Introduction}

In this paper we consider the problem of bounding the number of lattice points on short arcs of circles and ellipses and the problem of bounding the number of divisors of a positive integer lying in a short interval. The latter problem is closely related to that of estimating the $L^4$-norm of trigonometric polynomials with frequencies in the set of squares. We will obtain an estimate for the $L^4$-norm of such polynomials with squares replaced by the values of any given integer-valued polynomial of degree at least two.

For a positive integer $n$ we put $\operatorname{rad}(n)=\prod_{p\mid n}p$. We will use the following special case of the joint radical inequality  \cite{OpenAI.Joint}.

\begin{proposition}\label{P.VOJTA}
For any positive integer $r$ and any rational number $\eta\in (0,1)$ there exist a nonzero polynomial $P\in\mathbb{Q}[t_1,\ldots,t_r]$ and a positive constant $C_0$ with the following property. Let $z_j=a_j/b_j$, where $a_j,b_j$ are positive integers with $a_j>b_j$ and $(a_j,b_j)=1$ for $1\le j\le r$. If $P(z_1,\ldots,z_r)\ne 0$, then
\begin{equation}\label{Vojta.rational}
(1-\eta)\sum_{j=1}^r\log a_j\le \log\operatorname{rad}\bigg(\prod_{j=1}^r a_jb_j(a_j-b_j)\bigg)+C_0.
\end{equation}
\end{proposition}

\begin{proof}
We first recall the joint radical inequality~\cite{OpenAI.Joint}
in the case of rational numbers.

Let $x=a/b$ be a nonzero rational number, where $a,b$ are
integers with $b>0$ and $(a,b)=1$. The logarithmic height
of $x$ is defined by
\[
h(x)=\log\max\{|a|,b\}.
\]
Further, we put
\[
S(x)=\{p:p\text{ is a prime and }p\mid ab\}.
\]
Thus, $S(x)$ is the set of all primes dividing the numerator
or the denominator of $x$ written in lowest terms.

Let $z_1,\ldots,z_r\in\mathbb{Q}\setminus\{0,1\}$. The
logarithmic joint radical of $z_1,\ldots,z_r$ is defined by
\[
R(z_1,\ldots,z_r)=\sum_{p\in S}\log p,
\]
where
\[
S=\bigcup_{j=1}^r\big(S(z_j)\cup S(1-z_j)\big).
\]
In other words, the sum is taken over all primes dividing
the numerator or the denominator of at least one of the
numbers
\[
z_1,1-z_1,\ldots,z_r,1-z_r
\]
written in lowest terms. Each such prime is counted only once.

In the case $K=\mathbb{Q}$, $u=1$ and $\iota=\{1,\ldots,r\}$,  the joint radical inequality~\cite{OpenAI.Joint} is the following statement. For $r\in \mathbb{N}$ and a rational number $\eta\in (0,1)$ there exist a nonzero polynomial
$P\in\mathbb{Q}[t_1,\ldots,t_r]$ and a positive constant
$C_0$ such that
\begin{equation}\label{eq:joint.rad.ineq}
(1-\eta)\sum_{j=1}^r h(z_j)
\le R(z_1,\ldots,z_r)+C_0
\end{equation}
for any $z_1,\ldots,z_r\in\mathbb{Q}\setminus\{0,1\}$ with
$P(z_1,\ldots,z_r)\ne 0$.

Now let $z_j=a_j/b_j$, where $a_j,b_j$ are as in the
statement of the proposition. Since $a_j>b_j>0$ and
$(a_j,b_j)=1$, we have
\[
h(z_j)=\log\max\{a_j,b_j\}=\log a_j.
\]
Further, since $(a_j-b_j,b_j)=(a_j,b_j)=1$, both fractions
\[
z_j=\frac{a_j}{b_j},\qquad
1-z_j=\frac{b_j-a_j}{b_j}
\]
are irreducible. Hence,
\[
S(z_j)\cup S(1-z_j)
=\{p:p\text{ is a prime and }p\mid a_jb_j(a_j-b_j)\}.
\]
Thus, putting
\[
B=\prod_{j=1}^r a_jb_j(a_j-b_j),
\]
we obtain
\[
S=\{p:p\text{ is a prime and }p\mid B\}.
\]
It follows that
\[
R(z_1,\ldots,z_r)=\sum_{p\mid B}\log p
=\log\prod_{p\mid B}p
=\log\operatorname{rad}(B).
\]
Applying \eqref{eq:joint.rad.ineq}, we get
\eqref{Vojta.rational}.
\end{proof}

Proposition \ref{P.VOJTA} is a special case of Vojta's conjecture \cite[Conjecture 2.3]{Vojta} corresponding to the product of $r$ projective lines over $\mathbb{Q}$ with the three marked points $0$, $1$, and $\infty$ on each line. For $r=1$, see the discussion following Conjecture 2.3 in \cite{Vojta}. See also \cite[Theorem A]{OpenAI.Vojta}.

We first consider the problem of bounding the number of lattice points on short arcs of circles. In \cite[Conjecture 14]{Cilleruelo.Granville}, Cilleruelo and Granville conjectured that for any $\varepsilon\in (0,1)$ there is a positive constant $C(\varepsilon)$ such that on any arc of length $R^{1-\varepsilon}$ of the circle $u^2+v^2=R^2$ there are at most $C(\varepsilon)$ lattice points. Cilleruelo and C\'{o}rdoba \cite{Cilleruelo.Cordoba} showed that for any positive integer $r$ an arc of length less than
\[
\sqrt{2}R^{1/2-1/(4[r/2]+2)}
\]
contains at most $r$ lattice points (here $[x]$ denotes the integral part of $x$). In particular, the conjecture holds for $\varepsilon>1/2$.

Let $Q(u,v)=au^2+buv+cv^2$ be a positive definite binary quadratic form with integer coefficients. For a set $E\subseteq\mathbb{R}^2$ we put
\[
\operatorname{diam}_Q E=\sup_{(u,v),(u',v')\in E}Q(u-u',v-v')^{1/2}.
\]
If $E$ is empty, we put $\operatorname{diam}_Q E=0$. We prove the following result.

\begin{theorem}\label{T.ELLIPSE.UNIFORM}
Let $\varepsilon>0$. For any integer $m\ge 2$, any positive definite binary quadratic form $Q(u,v)=au^2+buv+cv^2$ with integer coefficients, and any set $E\subseteq\mathbb{R}^2$ with $\operatorname{diam}_Q E\le m^{1/2-\varepsilon}$, we have
\begin{equation}\label{ellipse.uniform}
\#\{(u,v)\in E\cap\mathbb{Z}^2:Q(u,v)=m\}\ll _{\varepsilon} 1.
\end{equation}
\end{theorem}

Let
\[
\operatorname{diam} E=\sup_{(u,v), (u',v')\in E}|(u-u',v-v')|.
\]
Theorem \ref{T.ELLIPSE.UNIFORM} implies the following result.

\begin{corollary}\label{T.ELLIPSE}
Let $Q(u,v)=au^2+buv+cv^2$ be a fixed positive definite binary quadratic form with integer coefficients. Then for any $\varepsilon>0$, any positive integer $m$, and any set $E\subseteq\mathbb{R}^2$ with $\operatorname{diam} E\le m^{1/2-\varepsilon}$, we have
\begin{equation}\label{ellipse.main}
\#\{(u,v)\in E\cap\mathbb{Z}^2:Q(u,v)=m\}\ll _{Q,\varepsilon} 1.
\end{equation}
\end{corollary}

Taking $Q(u,v)=u^2+v^2$, $m=R^2$ and replacing $\varepsilon$ by $\varepsilon/2$ in Corollary \ref{T.ELLIPSE}, we obtain the following corollary, which proves the conjecture of Cilleruelo and Granville \cite[Conjecture 14]{Cilleruelo.Granville}.  We note that the diameter of an arc is not greater than its length. We may assume that $R^2$ is a positive integer, since otherwise the circle contains no lattice points.

\begin{corollary}\label{C.CIRCLE}
For any $\varepsilon\in (0,1)$ the number of lattice points on an arc of length at most $R^{1-\varepsilon}$ of the circle $u^2+v^2=R^2$ is $O_{\varepsilon}(1)$, uniformly in $R>0$ and in the choice of the arc.
\end{corollary}

We next consider divisors in short intervals. For a positive integer $m$ and real numbers $x,y$ with $1\le x\le y$, we put
\[
\tau(m;x,y)=\#\{d\in\mathbb{N}:d\mid m\text{ and }x\le d\le y\}.
\]
I.~Z. Ruzsa conjectured that for any $\varepsilon>0$ the inequality
\begin{equation}\label{Ruzsa.conj}
\tau(m;\sqrt{m},\sqrt{m}+m^{1/2-\varepsilon})\ll _{\varepsilon} 1
\end{equation}
holds for any positive integer $m$ (see Erd\H{o}s and Rosenfeld \cite{Erdos.Rosenfeld} and Gabdullin \cite[Conjecture 1.7]{Gabdullin}). The case $\varepsilon\ge 1/4$ follows from an elementary argument. Indeed, if $d$ is a divisor of $m$ and $d\ge \sqrt{m}$, then
\[
d+\frac{m}{d}-2\sqrt{m}=\frac{(d-\sqrt{m})^2}{d}=:A_d\ge 0.
\]
The function $f(t)= t + m/t$ is increasing on $[\sqrt{m},+\infty)$. Hence, \[
 A_d \le \frac{\sqrt{m}}{\sqrt{m}+ m^{1/4}}<1,
 \]
if $\sqrt{m}\le d\le \sqrt{m}+m^{1/4}$. We obtain
\[
2\sqrt{m}\le f(d)= d+ \frac{m}{d}< 2\sqrt{m}+ 1.
\]
The interval $[2\sqrt{m}, 2\sqrt{m}+1)$ contains only one integer. For every $d\mid m$, $f(d)$ is an integer. Using again the fact that $f$ is strictly increasing on $[\sqrt{m},+\infty)$, we see that there is at most one $d\mid m$ with $\sqrt{m}\le d\le \sqrt{m}+ m^{1/4}$. Hence, $\tau(m; \sqrt{m}, \sqrt{m}+ m^{1/4})\le 1$.

In \cite[Conjecture 1.5]{Gabdullin}, Gabdullin formulated
the following conjecture closely related to \eqref{Ruzsa.conj}.
For any $\gamma\in (0,1)$ there exists a positive constant $C(\gamma)$ such that
\begin{equation}\label{Gabdullin.conj}
\max_{m\le 3N^{1+\gamma}}\tau(m;2N,2N+2N^\gamma)\le C(\gamma)
\end{equation}
for any positive integer $N$. He proved that \eqref{Gabdullin.conj} holds if $\gamma<\gamma_0$, where $\gamma_0=(\sqrt{5}-1)/2$. More precisely, by \cite[Theorem 1.6]{Gabdullin}, if $\varepsilon>0$ and $k=N^{\gamma_0-\varepsilon}$, then
\[
\max_{m\le 3Nk}\tau(m;2N,2N+2k)\ll \varepsilon^{-1}
\]
in the range $0<\varepsilon<\gamma_0$, with an absolute implied constant.

We obtain the following result.

\begin{theorem}\label{T.DIVISORS}
For any $\varepsilon>0$ there exists a positive constant $C(\varepsilon)$ such that
\begin{equation}\label{divisors.main}
\tau(m;x,x+xm^{-\varepsilon})\le C(\varepsilon)
\end{equation}
for any positive integer $m$ and any real number $x\ge 1$.
\end{theorem}

Taking $x=\sqrt{m}$ in Theorem \ref{T.DIVISORS}, we obtain the following corollary, which proves Ruzsa's conjecture \eqref{Ruzsa.conj}.

\begin{corollary}\label{C.Ruzsa}
For any $\varepsilon>0$ there exists a positive constant $C(\varepsilon)$ such that the inequality
\[
\tau(m;\sqrt{m},\sqrt{m}+m^{1/2-\varepsilon})\le C(\varepsilon)
\]
holds for every positive integer $m$.
\end{corollary}

Also, from Theorem \ref{T.DIVISORS} we obtain the following result.

\begin{corollary}\label{C.GABDULLIN}
Let $A>0$, $B>0$, and $\gamma\in (0,1)$. For any real number $x\ge 1$ and any positive integer $m$ with $m\le Bx^A$ we have
\begin{equation}\label{divisors.power}
\tau(m;x,x+Bx^\gamma)\ll _{A,B,\gamma} 1.
\end{equation}
\end{corollary}

In particular, taking $x=2N$ and choosing $A=1+\gamma$ and $B$ sufficiently large in \eqref{divisors.power}, we obtain \eqref{Gabdullin.conj} for any $\gamma\in (0,1)$, which proves the conjecture of Gabdullin.

One of the motivations for \eqref{Gabdullin.conj} is the problem of estimating the $L^4$-norm of trigonometric polynomials with frequencies in the set of squares. For a trigonometric polynomial $f$ and $p\ge 1$ we define
\[
\|f\|_p=\bigg(\int_0^1 |f(t)|^p\,dt\bigg)^{1/p}.
\]
Throughout the paper, $e(t)=\exp(2\pi it)$. Cilleruelo and C\'{o}rdoba \cite{Cilleruelo.Cordoba} asked whether for any $\gamma\in (0,1)$ there exists a positive constant $c(\gamma)$ such that
\begin{equation}\label{CC.conj}
\|f\|_4\le c(\gamma)\|f\|_2
\end{equation}
for any trigonometric polynomial $f$ with frequencies in the set $\{n^2:N\le n\le N+N^\gamma\}$, where $N$ is a positive integer. Gabdullin showed that \eqref{Gabdullin.conj} implies \eqref{CC.conj}, and so obtained \eqref{CC.conj} for any $\gamma<\gamma_0$. In the recent preprint \cite{Wang.Xiong}, Wang and Xiong prove \eqref{CC.conj} with $c(\gamma)\ll (1-\gamma)^{-1/4}$ and show that this dependence on $\gamma$ is optimal as $\gamma$ tends to one.

In the case of cubes, Gabdullin and Konyagin \cite{Gabdullin.Konyagin} showed that if $0<\varepsilon<2/3$, then
\[
\|f\|_4\ll \varepsilon^{-1/4}\|f\|_2
\]
for any trigonometric polynomial $f$ with frequencies in the set $\{n^3:N\le n\le N+N^{2/3-\varepsilon}\}$, with an absolute implied constant. They also showed that the set $\{n^3:N\le n\le N+(N/2)^{1/2}\}$ is a Sidon set. We obtain an estimate of the form \eqref{CC.conj} with squares replaced by cubes and, more generally, by the values of any fixed integer-valued polynomial of degree at least two.

In what follows, an integer-valued polynomial is a polynomial $F\in\mathbb{Q}[t]$ such that $F(n)\in\mathbb{Z}$ for any $n\in\mathbb{Z}$. We first prove an estimate for the number of representations of a nonzero integer as the difference of two values of such a polynomial.

\begin{theorem}\label{T.DIFFERENCES}
Let $F$ be an integer-valued polynomial of degree at least two and let $\gamma\in (0,1)$. Then, for any positive integer $N$ and any nonzero integer $m$, we have
\begin{equation}\label{differences.main}
\#\{(u,v)\in\mathbb{N}^2:N\le u,v\le N+N^\gamma,\ F(u)-F(v)=m\}\ll _{F,\gamma} 1.
\end{equation}
\end{theorem}

We will deduce from Theorem \ref{T.DIFFERENCES} the following result.

\begin{corollary}\label{C.FOURTH}
Let $F$ and $\gamma$ be as in Theorem \ref{T.DIFFERENCES}. For any positive integer $N$ and any trigonometric polynomial $f$ with frequencies in the set
\[
\mathcal{A}_{F}(N,\gamma)=\{F(n):n\in\mathbb{N},\ N\le n\le N+N^\gamma\},
\]
we have
\begin{equation}\label{fourth.main}
\|f\|_4\ll _{F,\gamma} \|f\|_2,
\end{equation}
where the constant implied by the $\ll $-symbol does not depend on $N$ or on the coefficients of $f$.
\end{corollary}

Taking $F(n)=n^l$, where $l\ge 2$ is an integer, in Corolllary \ref{C.FOURTH}, we obtain the following result.

\begin{corollary}\label{COR.n.l}
Let $l\ge 2$ be an integer and $\gamma \in (0,1)$. Then there exists a positive constant $C(l, \gamma)$ such that
\[
\bigg\|\sum_{N\le n\le N+N^\gamma}a_n e(n^l t)\bigg\|_4
\le C(l,\gamma)\bigg(\sum_{N\le n\le N+N^\gamma}|a_n|^2\bigg)^{1/2}
\]
for every positive integer $N$ and for any complex numbers $a_n$, $N\le n\le N+N^{\gamma}$.
\end{corollary}

 For $l=2$, this is \eqref{CC.conj}. For $l=3$ we extend the range of $\gamma$ in the result of Gabdullin and Konyagin \cite{Gabdullin.Konyagin} to the whole interval $(0,1)$. Our argument, however, does not give the estimates for $C(l,\gamma)$ obtained in \cite{Wang.Xiong} and \cite{Gabdullin.Konyagin}.

In Section \ref{SECTION.HEIGHTS} we prove a preparatory lemma. We prove Theorem \ref{T.ELLIPSE.UNIFORM} and its corollaries in Section \ref{SECTION.ELLIPSES}. The proofs concerning divisors and trigonometric polynomials are given in Sections \ref{SECTION.DIVISORS} and \ref{SECTION.POLYNOMIALS}, respectively.

\section{Preparatory lemma}\label{SECTION.HEIGHTS}

We use $U\ll V$, $V\gg U$, or $U=O(V)$ to denote the estimate $|U|\le CV$ for some constant $C>0$, and write $U\asymp V$ if $U\ll V\ll U$. By $\#E$ we denote the number of elements of a finite set $E$.

We will need the following simple lemma.

\begin{lemma}\label{L.GRID}
Let $r$ be a positive integer and $P\in\mathbb{Q}[t_1,\ldots,t_r]$ a nonzero polynomial. Put $M=\max_{1\le i\le r}\deg_{t_i}P$. If $T\subseteq\mathbb{Q}$ is a finite set with $\#T>M$, then there exist $z_1,\ldots,z_r\in T$ such that $P(z_1,\ldots,z_r)\ne 0$.
\end{lemma}

\begin{proof}
For $r=1$ the assertion follows from the fact that a nonzero polynomial of degree $M$ has at most $M$ roots. Let $r\ge 2$ and suppose that the assertion is true for polynomials of $r-1$ variables. We write
\[
P(t_1,\ldots,t_r)=\sum_{j=0}^M P_j(t_1,\ldots,t_{r-1})t_r^j.
\]
There is an index $j$ for which $P_j$ is not identically zero. Since the degree of $P_j$ in each of its variables does not exceed $M$, by the induction hypothesis there exist $z_1,\ldots,z_{r-1}\in T$ such that $P_j(z_1,\ldots,z_{r-1})\ne 0$. Hence $P(z_1,\ldots,z_{r-1},t_r)$ is a nonzero polynomial of degree at most $M$. Since $\#T>M$, there exists $z_r\in T$ for which $P(z_1,\ldots,z_r)\ne 0$. The lemma is proved.
\end{proof}

\section{Lattice points on short arcs}\label{SECTION.ELLIPSES}

\begin{proof}[Proof of Theorem \ref{T.ELLIPSE.UNIFORM}]
We choose a positive rational number $\eta$ and a positive integer $r$ such that
\begin{equation}\label{ellipse.parameters}
\eta<\min\{1,\varepsilon/6\},\qquad \frac{r\varepsilon}{2}>8.
\end{equation}
Let $P$ and $C_0$ be as in Proposition \ref{P.VOJTA} with these values of $r$ and $\eta$, and put $M=\max_{1\le j\le r}\deg_{t_j}P$. Hence, $\eta$, $r$, $C_0$, and $M$ depend only on $\varepsilon$.

We write $Q(u,v)=au^2+buv+cv^2$ and put $D=4ac-b^2$. Since $Q$ is positive definite, we have $a>0$ and $D>0$.

Let
\[
\Omega=\{(u,v)\in E\cap\mathbb{Z}^2: Q(u,v)=m\},\qquad k=\#\Omega.
\]
If $k\le 1$, there is nothing to prove. Suppose that $k\ge 2$ and let $(u_0,v_0)$ be one of these pairs. For any other pair $(u,v)$ counted in $\Omega
$ we put
\[
s=(2au_0+bv_0)u+(bu_0+2cv_0)v,\qquad w=uv_0-u_0v.
\]
Since $Q(u,v)=Q(u_0,v_0)=m$, we have
\begin{equation}\label{difference.ellipse}
0<2m-s=Q(u-u_0,v-v_0)\le (\operatorname{diam}_Q E)^2\le m^{1-2\varepsilon}.
\end{equation}
In particular, $m<s<2m$. To obtain a relation between $s$ and $w$, we first write
\[
4aQ(u,v)=(2au+bv)^2+Dv^2.
\]
We put
\[
x=2au+bv,\quad y=\sqrt{D}\,v,\qquad
x_0=2au_0+bv_0,\quad y_0=\sqrt{D}\,v_0.
\]
Then
\[
x^2+y^2=4aQ(u,v),\qquad
x_0^2+y_0^2=4aQ(u_0,v_0).
\]
Further, since $D=4ac - b^2$, we have
\begin{align*}
xx_0+yy_0&=(2au+bv)(2au_0+bv_0)+Dvv_0=2as,\\
xy_0-x_0y&=\sqrt{D}\big((2au+bv)v_0-(2au_0+bv_0)v\big)
=2a\sqrt{D}\,w.
\end{align*}
Thus, by Lagrange's identity,
\begin{align*}
16a^2Q(u,v)Q(u_0,v_0)
&=(x^2+y^2)(x_0^2+y_0^2)\\
&=(xx_0+yy_0)^2+(xy_0-x_0y)^2\\
&=4a^2(s^2+Dw^2).
\end{align*}
Dividing both sides by $4a^2$, we obtain
\[
4Q(u,v)Q(u_0,v_0)=s^2+D w^2.
\]
Since $Q(u,v)=Q(u_0, v_0)=m$, we get
\begin{equation}\label{square.identity}
(2m-s)(2m+s)=Dw^2.
\end{equation}
Since $m<s<2m$, we have $w\ne 0$. Hence, by \eqref{difference.ellipse} and \eqref{square.identity},
\[
D\le Dw^2\le 4m^{2-2\varepsilon}\le 4m^2.
\]

We put $h=2m-s$ and assign to the pair $(u,v)$ the rational number
\begin{equation}\label{ellipse.fraction}
z=\frac{4m}{h}.
\end{equation}
We denote by $T$ the set of all rational numbers obtained in this way. Let us show that for any fixed $z\in T$ there are at most two pairs $(u,v)\in\Omega$ corresponding to $z$.

Indeed, let $z\in T$ be fixed. By \eqref{ellipse.fraction}, we have
\[
h=\frac{4m}{z},\qquad s=2m-\frac{4m}{z}.
\]
Thus the integers $h$ and $s$ are uniquely determined by $z$. Further, by \eqref{square.identity}, we have
\[
w^2=\frac{4m^2-s^2}{D}.
\]
Hence there are at most two possible values of $w$ corresponding to the given value of $z$.

On the other hand, for any fixed values of $s$ and $w$, the pair $(u,v)$ is uniquely determined. Indeed, by the definition of $s$ and $w$, we have
\[
\begin{cases}
(2au_0+bv_0)u+(bu_0+2cv_0)v=s,\\
v_0u-u_0v=w.
\end{cases}
\]
The determinant of this system of linear equations is equal to
\begin{align*}
&-(2au_0+bv_0)u_0-(bu_0+2cv_0)v_0\\
&=-2(au_0^2+bu_0v_0+cv_0^2)
=-2Q(u_0,v_0)=-2m\ne 0.
\end{align*}
Thus, for any $z\in T$, there are at most two pairs $(u,v)\in\Omega$ corresponding to $z$.

Since we have assigned a number $z\in T$ to each of the $k-1$ pairs $(u,v)\in\Omega$ distinct from $(u_0,v_0)$, we have $k-1\le 2\#T$. Therefore
\begin{equation}\label{ellipse.count}
k\le 2\#T+1.
\end{equation}

Let $z\in T$ and write $z=a'/b'$ with positive coprime integers $a',b'$. Putting $g=(4m,h)$, we have $a'=4m/g$ and $b'=h/g$. In particular, $a'\mid 4m$. By \eqref{ellipse.fraction} and \eqref{difference.ellipse}, we have
\[
\frac{b'}{a' }=\frac{h}{4m} \le \frac{m^{-2\varepsilon}}{4}.
\]
Hence,
\begin{equation}\label{small.integer}
0<b'\le \frac{a'}{4}m^{-2\varepsilon}<a'.
\end{equation}
It follows from \eqref{square.identity} that $h(4m-h)=Dw^2$, and hence
\begin{equation}\label{square.reduced}
b'(a'-b')=D\bigg(\frac{w}{g}\bigg)^2.
\end{equation}
Suppose that $p$ is a prime dividing $b'(a'-b')$ and that $p\nmid D$. From \eqref{square.reduced} we see that the exponent of $p$ in $b'(a'-b')$ is even. Thus, taking into account \eqref{small.integer}, we have
\begin{equation}\label{rad.small}
\prod_{\substack{p\mid b'(a'-b')\\p\nmid D}}p\le \big(b'(a'-b')\big)^{1/2}\le (b' a')^{1/2}\le \frac{a'}{2}m^{-\varepsilon}.
\end{equation}

 Suppose that $\#T>M$. By Lemma \ref{L.GRID}, there exist $z_1,\ldots,z_r\in T$ such that $P(z_1,\ldots,z_r)\ne 0$. For $1\le j\le r$ write $z_j=a_j/b_j$ with $(a_j,b_j)=1$.
We put
\[
R=\operatorname{rad}\bigg(\prod_{j=1}^r a_jb_j(a_j-b_j)\bigg).
\]

Let $p$ be a prime dividing $R$. Since $a_j\mid 4m$ for every
$1\le j\le r$, we see that if $p\nmid 4Dm$, then
$p\mid b_j(a_j-b_j)$ for some $1\le j\le r$. Therefore
\[
R\le \operatorname{rad}(4Dm)
\prod_{j=1}^r
\prod_{\substack{p\mid b_j(a_j-b_j)\\p\nmid D}}p.
\]
We note that on the right-hand side of this inequality the same
prime may occur several times, whereas on the left-hand side
each prime occurs only once. Applying \eqref{rad.small} for
each $1\le j\le r$, we obtain
\[
R\le \operatorname{rad}(4Dm)
\prod_{j=1}^r\bigg(\frac{a_j}{2}m^{-\varepsilon}\bigg)
\le \operatorname{rad}(4Dm)
\prod_{j=1}^r(a_jm^{-\varepsilon}).
\]
Taking logarithms, we get
\begin{align}\label{quadratic.radical}
\log\operatorname{rad}\bigg(\prod_{j=1}^r a_jb_j(a_j-b_j)\bigg)
&\le \log\operatorname{rad}(4Dm)+\sum_{j=1}^r\log(a_jm^{-\varepsilon})\notag\\
&\le \sum_{j=1}^r\log a_j-r\varepsilon\log m+\log(4Dm).
\end{align}
Since $D\le 4m^2$, $a_j\le 4m$, and $m\ge 2$, we obtain
\begin{equation}\label{ellipse.constants}
\log(4Dm)\le 7\log m,\qquad \log a_j\le 3\log m
\end{equation}
for every $1\le j\le r$.
Applying \eqref{Vojta.rational} to $z_1,\ldots,z_r$, we get by \eqref{quadratic.radical} and \eqref{ellipse.constants} that
\[
(1-\eta)\sum_{j=1}^r\log a_j\le \sum_{j=1}^r\log a_j-(r\varepsilon-7)\log m+C_0.
\]
Consequently, by \eqref{ellipse.constants},
\begin{align*}
(r\varepsilon-7)\log m&\le \eta\sum_{j=1}^r\log a_j+C_0\\
&\le 3r\eta\log m+C_0.
\end{align*}
We find
\[
(r(\varepsilon - 3\eta) - 7) \log m \le C_0.
\]
By \eqref{ellipse.parameters}, we have $r(\varepsilon-3\eta)-7>1$, and so $\log m<C_0$. Thus we have shown that if $m>\exp(C_0)$, then $\#T\le M$, and hence, by \eqref{ellipse.count}, $k\le 2M+1$.

It remains to consider the case $m\le \exp(C_0)$. By \eqref{difference.ellipse}, the integer $h$ can take at most $m$ distinct values. It follows from \eqref{ellipse.fraction} that $\#T\le m$. By \eqref{ellipse.count}, we obtain $k\le 2m+1\le 2\exp(C_0)+1$. Since $M$ and $C_0$ depend only on $\varepsilon$, we obtain \eqref{ellipse.uniform}. This completes the proof of Theorem \ref{T.ELLIPSE.UNIFORM}.
\end{proof}

\begin{proof}[Proof of Corollary \ref{T.ELLIPSE}]
Let $Q$ be fixed. There is a positive constant $c_1$ depending only on $Q$ such that
\[
Q(u,v)^{1/2}\le c_1|(u,v)|
\]
for every $(u,v)\in \mathbb{R}^2$. We obtain
\[
\operatorname{diam}_Q E\le c_1\operatorname{diam} E.
\]
Hence, if $\operatorname{diam} E\le m^{1/2-\varepsilon}$, we have
\[
\operatorname{diam}_Q E\le c_1m^{1/2-\varepsilon}\le m^{1/2-\varepsilon/2}
\]
for $m\ge m_{0}(Q, \varepsilon)$, where $m_{0}(Q, \varepsilon)$ is sufficiently large constant depending only on $Q$ and $\varepsilon$. Applying Theorem \ref{T.ELLIPSE.UNIFORM} with $\varepsilon/2$ in place of $\varepsilon$, we obtain \eqref{ellipse.main}. We note that for every $m\in \mathbb{N}$
\[
A_{Q}(m):=\#\{(u,v)\in \mathbb{Z}^{2}: Q(u,v)=m\}<+\infty,
\]
since $Q$ is positive definite. If $m\le m_0(Q,\varepsilon)$, then
\[
\#\{(u,v)\in E\cap \mathbb{Z}^{2}: Q(u,v)=m\}\le \sum_{1\le j\le m_{0}(Q, \varepsilon)}A_{Q}(j)\ll_{Q, \varepsilon} 1.
\]
This proves the corollary and hence also Corollary \ref{C.CIRCLE}.
\end{proof}

\section{Divisors in short intervals}\label{SECTION.DIVISORS}

\begin{proof}[Proof of Theorem \ref{T.DIVISORS}]
We choose a positive rational number $\eta<\min\{1,\varepsilon/2\}$ and put $r=[4/\varepsilon]+1$, where $[t]$ denotes the integral part of $t$. Let $P$ and $C_0$ be as in Proposition \ref{P.VOJTA} with these values of $r$ and $\eta$, and put $M=\max_{1\le j\le r}\deg_{t_j}P$. Hence, $\eta$, $r$, $M$, and $C_0$ depend only on $\varepsilon$.

The case $m=1$ is immediate. Let $m\ge 2$ and suppose that the interval $[x,x+xm^{-\varepsilon}]$ contains $k\ge 2$ divisors of $m$, say
\[
x\le d_0<d_1<\ldots<d_{k-1}\le x+xm^{-\varepsilon}.
\]
We define
\[
T=\bigg\{\frac{d_j}{d_0}:1\le j\le k-1\bigg\}.
\]
Let $z=d_j/ d_0\in T$, and write $z=a/b$ with $(a,b)=1$ and $a>b\ge 1$. Since both the numerator and the denominator of the fraction $d_j/d_0$ divide $m$, we have $a\mid m$ and $b\mid m$. Moreover,
\[
\frac{a-b}{a}=\frac{d_j-d_0}{d_j}\le \frac{xm^{-\varepsilon}}{d_j}\le m^{-\varepsilon}.
\]
We thus have $a-b\le am^{-\varepsilon}$.

Suppose that $\#T>M$. By Lemma \ref{L.GRID}, there exist $z_1,\ldots,z_r\in T$ such that $P(z_1,\ldots,z_r)\ne 0$. For $1\le j\le r$ write $z_j=a_j/b_j$ with $(a_j,b_j)=1$. Since $a_j\mid m$ and $b_j\mid m$ for any $1\le j\le r$, we have
\[
\operatorname{rad}\bigg(\prod_{j=1}^r a_jb_j\bigg)
\le \operatorname{rad}(m).
\]
Taking into account that
\[
\operatorname{rad}(AB)\le \operatorname{rad}(A)
\operatorname{rad}(B)
\]
for any positive integers $A$ and $B$, we obtain
\begin{align*}
&\operatorname{rad}\bigg(\prod_{j=1}^r a_jb_j(a_j-b_j)\bigg)\\
&\le \operatorname{rad}\bigg(\prod_{j=1}^r a_jb_j\bigg)
\operatorname{rad}\bigg(\prod_{j=1}^r(a_j-b_j)\bigg)\\
&\le \operatorname{rad}(m)\prod_{j=1}^r(a_j-b_j).
\end{align*}
Further, since $a_j-b_j\le a_jm^{-\varepsilon}$ for any
$1\le j\le r$, we have
\begin{align*}
\log\operatorname{rad}\bigg(\prod_{j=1}^r a_jb_j(a_j-b_j)\bigg)
&\le \log\operatorname{rad}(m)+\sum_{j=1}^r\log(a_j-b_j)\\
&\le \log m+\sum_{j=1}^r\log a_j-r\varepsilon\log m\\
&=\sum_{j=1}^r\log a_j-(r\varepsilon-1)\log m.
\end{align*}

We apply \eqref{Vojta.rational} to the tuple $(z_1,\ldots,z_r)$. We obtain
\[
 (1-\eta) \sum_{j=1}^{r} \log a_j\le \sum_{j=1}^{r} \log a_j -(r\varepsilon -1) \log m+ C_0.
\]
Using also $a_j\le m$ for $1\le j\le r$, we find
\[
(r\varepsilon-1)\log m\le \eta\sum_{j=1}^r\log a_j+C_0\le r\eta\log m+C_0.
\]
Hence $(r(\varepsilon-\eta)-1)\log m\le C_0$. By the choice of $r$ and $\eta$, we have $r(\varepsilon-\eta)-1>1$. Consequently, $\log m<C_0$.

We have shown that if $m>\exp(C_0)$, then $k-1=\#T\le M$. If $m\le \exp(C_0)$, the number of all divisors of $m$ is at most $\exp(C_0)$. It follows that in \eqref{divisors.main} we can take $C(\varepsilon)=\max\{M+1,[\exp(C_0)]+1\}$. This completes the proof of Theorem \ref{T.DIVISORS} and hence Corollary \ref{C.Ruzsa}.
\end{proof}

\begin{proof}[Proof of Corollary \ref{C.GABDULLIN}]
Let $\delta=(1-\gamma)/(2A)>0$. Since $m\le Bx^A$, we have
\[
xm^{-\delta}\ge B^{-\delta}x^{(1+\gamma)/2}.
\]
Consequently, for $x$ large enough in terms of $A,B,\gamma$,
\[
Bx^\gamma\le xm^{-\delta}.
\]
It follows from Theorem \ref{T.DIVISORS} that
\[
\tau(m;x,x+Bx^\gamma)\le \tau(m;x,x+xm^{-\delta})\ll _{A,\gamma} 1.
\]
If $x$ is bounded in terms of $A,B,\gamma$, then, by $m\le Bx^A$, the number of all divisors of $m$ is $O_{A,B,\gamma}(1)$. This proves the corollary.
\end{proof}

\section{Trigonometric polynomials with polynomial frequencies}\label{SECTION.POLYNOMIALS}

\begin{proof}[Proof of Theorem \ref{T.DIFFERENCES}]
First suppose that $F\in\mathbb{Z}[t]$. Denote its degree by $l$, and write
\[
F(t)=a_l t^l+\ldots+a_0.
\]
Replacing $F$ by $-F$ if necessary, we may assume that $a_l>0$. For all sufficiently large $N$ the polynomial $F$ is strictly increasing on $[N,N+N^\gamma]$. We will assume that $N$ is sufficiently large in terms of $F,\gamma$ (the case of bounded $N$ can be dealt with by estimating the number all pairs $(u,v)$). By interchanging $u$ and $v$ we may suppose that $m>0$.

Let $u,v$ be integers satisfying
\begin{equation}\label{pair.restriction}
N\le v<u\le N+N^\gamma\qquad\text{and}\qquad F(u)-F(v)=m.
\end{equation}
We define the polynomial
\[
G(x,y)=\sum_{j=1}^l a_j\sum_{i=0}^{j-1}x^{j-1-i}y^i\in\mathbb{Z}[x,y].
\]
It is clear that
\begin{equation}\label{divided.difference}
F(u)-F(v)=(u-v)G(u,v).
\end{equation}
If $N\le u,v\le N+N^\gamma$, then, for $0\le i\le l-1$, we have
\[
u^{l-1-i}v^i=N^{l-1}+O_l(N^{l-2+\gamma}).
\]
Indeed, writing $u=N(1+\theta_1)$ and $v=N(1+\theta_2)$, where $0\le \theta_1,\theta_2\le N^{\gamma-1}$, and expanding the powers gives the asserted estimate. All the terms in $G(u,v)$ corresponding to $j<l$ are $O_F(N^{l-2})$. Hence there is a positive constant $c_1$ depending only on $F$ such that
\begin{equation}\label{G.estimate}
|G(u,v)-la_l N^{l-1}|\le c_1N^{l-2+\gamma}.
\end{equation}
For sufficiently large $N$, we have $la_l N^{l-1}-c_1 N^{l-2+\gamma}\ge 1$. We put
\begin{equation}\label{x.poly}
x=la_l N^{l-1}-c_1N^{l-2+\gamma}\asymp _F N^{l-1}.
\end{equation}
By \eqref{pair.restriction}, \eqref{divided.difference}, and \eqref{G.estimate}, the integer $G(u,v)$ is a positive divisor of $m$ belonging to the interval
\begin{equation}\label{G.interval}
[x,x+2c_1N^{l-2+\gamma}].
\end{equation}
In addition, $u-v\le N^\gamma$ and $G(u,v)\ll _F N^{l-1}$, so
\begin{equation}\label{m.poly}
m\ll _F N^{l-1+\gamma}.
\end{equation}

We put
\[
\gamma_1=\frac{l-2+\gamma}{l-1}\in (0,1),\qquad A_1=\frac{l-1+\gamma}{l-1}.
\]
It follows from \eqref{x.poly} and \eqref{m.poly} that $m\le B_1x^{A_1}$ for a positive constant $B_1$ depending on $F,\gamma$. Also, $2c_1 N^{l-2+\gamma}\le B_1 x^{\gamma_1}$ if $B_1$ is chosen sufficiently large. By Corollary \ref{C.GABDULLIN}, we have
\begin{equation}\label{poly.divisor.bound}
\tau(m;x,x+2c_1N^{l-2+\gamma})\le \tau(m;x,x+B_1x^{\gamma_1})\ll _{F,\gamma} 1.
\end{equation}

Now fix a positive divisor $d$ of $m$ belonging to the interval \eqref{G.interval}. For any pair $(u,v)$ satisfying \eqref{pair.restriction} and $G(u,v)=d$, we see from \eqref{divided.difference} that
\begin{equation}\label{eq:u-v=h}
u-v=\frac{m}{d}=h.
\end{equation}
The integer $h>0$ is fixed. Hence $v$ is a root of the polynomial
\[
F(t+h)-F(t)-m.
\]
Since this polynomial has degree $l-1$ and leading coefficient $la_lh\ne 0$, it has at most $l-1$ roots. By \eqref{eq:u-v=h}, we obtain that there are at most $l-1$ pairs $(u,v)$ satisfying \eqref{pair.restriction} and $G(u,v)=d$. Combining this fact with \eqref{poly.divisor.bound} yields \eqref{differences.main}.

Finally, let $F\in\mathbb{Q}[t]$ be an integer-valued polynomial of degree $l$. By P\'olya's theorem~\cite{Polya}, we have
\[
F(t)=\sum_{j=0}^l b_j\binom{t}{j},\qquad b_0,\ldots,b_l\in\mathbb{Z}.
\]
We see that $l!F\in\mathbb{Z}[t]$. Since the equality $F(u)-F(v)=m$ is equivalent to $(l!F)(u)-(l!F)(v)=l!m$, the result just proved, applied to $l!F$, implies the desired estimate. Theorem \ref{T.DIFFERENCES} is proved.
\end{proof}

We recall the following estimate (see \cite[Lemma 2.1]{Gabdullin}). For completenes, we give the proof.

\begin{lemma}\label{L.FOURTH}
Let $\mathcal{A}$ be a finite set of integers with at least two elements and let
\[
r_{\mathcal{A}}(m)=\#\{(a,b)\in\mathcal{A}^2:a-b=m\}.
\]
Then, for any trigonometric polynomial $f$ with frequencies in $\mathcal{A}$, we have
\[
\|f\|_4^4\le \bigg(1+\max_{m>0}r_{\mathcal{A}}(m)\bigg)\|f\|_2^4.
\]
\end{lemma}

\begin{proof}
 Write $f(t)=\sum_{a\in\mathcal{A}}c_a e(at)$ and put
\[
b_m=\sum_{\substack{a,b\in\mathcal{A}:\\a-b=m}}c_a\overline{c_b}.
\]
Grouping together the terms with the same value of $a-b$,
we obtain
\begin{align*}
|f(t)|^2&=f(t)\overline{f(t)}\\
&=\sum_{a,b\in\mathcal{A}}c_a\overline{c_b}e((a-b)t)\\
&=\sum_{m\in\mathbb{Z}}\bigg(
\sum_{\substack{a,b\in\mathcal{A}\\a-b=m}}
c_a\overline{c_b}\bigg)e(mt)\\
&=\sum_{m\in\mathbb{Z}}b_m e(mt).
\end{align*}
Since for any integers $m$ and $n$ we have
\[
\int_0^1 e((m-n)t)\,dt=
\begin{cases}
1,&\text{if }m=n,\\
0,&\text{if }m\ne n,
\end{cases}
\]
it follows that
\begin{align*}
\|f\|_4^4
&=\int_0^1|f(t)|^4\,dt\\
&=\int_0^1\bigg|\sum_{m\in\mathbb{Z}}b_m e(mt)\bigg|^2\,dt\\
&=\sum_{m,n\in\mathbb{Z}}b_m\overline{b_n}
\int_0^1 e((m-n)t)\,dt\\
&=\sum_{m\in\mathbb{Z}}|b_m|^2.
\end{align*}
Note that $b_0=\sum_{a\in\mathcal{A}}|c_a|^2=\|f\|_2^2$. For $m\ne 0$, the Cauchy--Schwarz inequality gives
\[
|b_m|^2\le r_{\mathcal{A}}(m)\sum_{\substack{a,b\in\mathcal{A}:\\a-b=m}}|c_a|^2|c_b|^2.
\]
Since $r_{\mathcal{A}}(-m)=r_{\mathcal{A}}(m)$, we obtain
\begin{align*}
\|f\|_4^4&\le \|f\|_2^4+\bigg(\max_{m>0}r_{\mathcal{A}}(m)\bigg)\sum_{\substack{a,b\in\mathcal{A}:\\a\ne b}}|c_a|^2|c_b|^2\\
&\le \bigg(1+\max_{m>0}r_{\mathcal{A}}(m)\bigg)\|f\|_2^4.
\end{align*}
Lemma \ref{L.FOURTH} is proved.
\end{proof}

\begin{proof}[Proof of Corollary \ref{C.FOURTH}]
Let $\mathcal{A}=\mathcal{A}_F(N,\gamma)$ and let $m>0$. Suppose that $\# \mathcal{A}\ge 2$. By the definition of $\mathcal{A}$, for any pair
$(a,b)\in\mathcal{A}^2$ with $a-b=m$ there exist positive
integers $u$ and $v$ such that
\[
N\le u,v\le N+N^\gamma,\qquad F(u)=a,\qquad F(v)=b.
\]
It is clear that distinct pairs $(a,b)$ correspond to distinct pairs
$(u,v)$. Hence, by Theorem \ref{T.DIFFERENCES}, we have
\[
r_{\mathcal{A}}(m)\le
\#\{(u,v)\in\mathbb{N}^2:N\le u,v\le N+N^\gamma,\
F(u)-F(v)=m\}\ll _{F,\gamma} 1.
\]
 Hence \eqref{fourth.main} follows from Lemma \ref{L.FOURTH}. If $\mathcal{A}$ has only one element, then $\|f\|_4=\|f\|_2$, and so the result holds in this case as well. This completes the proof of Corollary \ref{C.FOURTH} and hence Corollary \ref{COR.n.l}.
\end{proof}

\section{Acknowledgments}
This article is an output of a research project (HSE-BR-2025-024) implemented as part of the Basic Research Program at HSE University.

\end{document}